\documentclass[11pt,reqno]{amsart}

\usepackage[english]{babel}

\usepackage[letterpaper,top=2cm,bottom=2cm,left=3cm,right=3cm,marginparwidth=1.75cm]{geometry}

\usepackage{amsmath, amsrefs, enumitem, mathtools, lmodern, microtype, mathrsfs, listings, tikz-cd, float}
\usepackage{amssymb}
\usepackage{graphicx}
\usepackage[colorlinks=true, allcolors=blue]{hyperref}
\usepackage{comment}
\usepackage{enumerate}

\newcommand{\N}{\mathbb{N}}
\newcommand{\C}{\mathbb{C}}
\newcommand{\al}{\alpha}
\newcommand{\be}{\beta}
\newcommand{\ga}{\gamma}
\newcommand{\de}{\delta}

\usepackage[colorlinks=true, allcolors=blue]{hyperref}
\theoremstyle{plain}
\newtheorem{theorem}{Theorem}[section]
\newtheorem{corollary}[theorem]{Corollary}
\newtheorem{lemma}[theorem]{Lemma}

\newtheorem{rem}[theorem]{Remark}

\theoremstyle{definition}

\numberwithin{equation}{section}

\title{On two part partitions}
\author{Kilian Rausch and Johann Stumpenhusen}
\date{October 2026}
\address{Department of Mathematics and Computer Science, Division of Mathematics, University of Cologne, Weyertal 86-90, 50931 Cologne, Germany}
\email{krausch1@uni-koeln.de}
\email{jstumpen@math.uni-koeln.de}

\begin{document}

% Damit die funktionieren, darf man nicht '\\' benutzen, sondern nur doppelte Zeilenumbrüche im Code.
\clubpenalty = 10000
\widowpenalty = 10000
\displaywidowpenalty = 10000 
\subjclass[2020]{05A19, 05A20, 11P81, 11P82}
\keywords{combinatorial identities, partitions, $q$-series}
\maketitle

\begin{abstract}
    We study the generating function of the number of partitions of $n$ into exactly two distinct parts, each occurring with odd multiplicity, i.e., $n=(2r_1+1)x+(2r_2+1)y$ with $1\leq x<y$, weighted by $(-1)^{\lfloor \frac{r_1}{2} \rfloor+\lfloor \frac{r_2}{2} \rfloor}.$ We denote this weighted count by $s(n).$ A formula for $s(n)$ is established, implying a lower bound. Lastly, a decomposition of the generating function into an eta quotient and a product of two lacunary $q$-series is derived. 
\end{abstract}
\section{Introduction}
For a natural number $n$ a partition $\lambda=\!\left(\lambda_1,\lambda_2,...,\lambda_s\right)$ of $n$ is a decomposition of $n$ into weakly decreasing positive integers such that $\sum_{i=1}^s \lambda_i=n.$ The number of all partitions of a number $n$ is denoted by $p(n). $ By convention we set $p(0):=1.$ 
For $|q|<1$ the generating function for the number of partitions is given by
\begin{align*}
    \sum_{n=0}^\infty p(n)q^n = \prod_{n=1}^\infty \left(1-q^n\right)^{-1}.
\end{align*}
The right-hand side of this expression is closely related to the $q$-Pochhammer symbol. For $a\in \mathbb{C}$ and $n \in \mathbb{N}_0 \cup \{\infty\}$ we denote the $q$-Pochhammer symbol  by $(a;q)_n:= \prod_{m=0}^{n-1} \left(1-aq^m \right)$ here and throughout.

Historically, partitions with a multitude of different restrictions on their parts were considered.  Partitions with distinct parts \cite{AndToP} and partitions with parts of certain parity  \cite{AndDast}  constitute well-known examples  of these restricted partitions. 
Recently, Merca \cite{twoblockpart} considered the weighted number of partitions of $n$ into two distinct parts with odd multiplicity, i.e.,
\begin{align*}
    n=(2r_1+1) x +(2r_2+1) y, \quad 1\leq x<y
\end{align*}
with $r_1,r_2 \in \mathbb{N}_0$ and weighted with $(-1)^{r_1+r_2}$, denoted by $a(n)$.
In the same paper, it was then shown that the generating function of $a(n)$ is given by
\begin{align*}
    A(q):=\sum_{n=1}^\infty a(n)q^n= \sum_{1\leq n_1< n_2} \frac{q^{n_1}}{1+q^{2n_1}}\frac{q^{n_2}}{1+q^{2n_2}}.
\end{align*}
Merca \cite{twoblockpart} proved that $a(n)$ is positive for $n \geq 3.$ This result is a direct consequence of a formula for $a(n)$, also derived by him. This formula contains the divisor sum $\sigma$ given, as usual, by
\begin{align*}
    \sigma(n):= \sum_{d|n} d
\end{align*}
and a similar sum containing the unique primitive Dirichlet character $\chi_4$ modulo $4$,  defined by
\begin{align*}
    \chi_4(n) := \begin{cases}
    1 & \text{if } n\equiv   1 \pmod 4,
\\ -1 & \text{if } n \equiv -1 \pmod 4,
\\ 0 & \text{otherwise}.
\end{cases}
\end{align*}
With this, we set 
\begin{align*}
    \lambda(n):= \sum_{d|n} \chi_4(d). 
\end{align*} The previous results are summarised in the following theorem. 
\begin{theorem}[\cite{twoblockpart}*{Theorem 1.1, Corollary 1.2}]\label{MercaFormula}
    For $n \geq 1$ it holds that
\begin{align*}
    a(n)= \frac{\sigma(n)-\lambda(n)}{4} - \frac{\sigma\!\left(  \frac{n}{2}\right)}{2} + \sigma\!\left( \frac{n}{4}\right). 
\end{align*}
    This implies
    \begin{align*}
        a(n) \geq 0
    \end{align*}
    and $a(n)=0$ holds if and only if $n\in\{1,2\}.$ 
\end{theorem}
Here and throughout $\sigma(n):=0$ if $n$ is not an integer, which is extended to all other upcoming functions defined via divisor sums. 
The author of \cite{twoblockpart} also showed that the generating function $A(q)$ can be written as a product of another generating function $P(q)$, namely, the one for the number of partitions with distinct odd parts and unrestricted even parts, i.e.,
\begin{align*}
    P(q):= \frac{\left(-q;q^2\right)_\infty}{\left(q^2;q^2\right)_\infty},
\end{align*}
and 
a theta-type correction series $U(q)$ defined by
\begin{align*}
    U(q):= \sum_{r=1}^\infty (-1)^{\triangle_{r-1}}\triangle_{ \lceil \frac{r}{2}\rceil} q^{\triangle_{r+1}},
\end{align*}
where $\triangle_n:= \frac{n(n+1)}{2}$ is the $n$\textit{-th triangular number}. 
\begin{theorem}[\cite{twoblockpart}*{Theorem 1.3}]\label{MercaFactor}
    The generating function of $a(n)$ factorises as
    \begin{align*}
        A(q)=P(q)U(q).
    \end{align*}
\end{theorem}
Motivated by the results presented by Merca, we study the related function
\begin{align}\label{genefunc}
    K(q):= \sum_{1 \leq n_1<n_2} \frac{q^{n_1}+q^{3n_1}}{1+q^{4n_1}} \frac{q^{n_2}+q^{3n_2}}{1+q^{4n_2}}.
\end{align}
This series constitutes the generating function of the weighted number of partitions of $n$ into two distinct parts with odd multiplicity, i.e., $n=(2r_1+1)x + (2r_2+1)y,$ $1 \leq x<y$ but now weighted with the factor $(-1)^{ \lfloor \frac{r_1}{2} \rfloor + \lfloor \frac{r_2}{2} \rfloor}.$ The number of these partitions, when taking these weights into account, is denoted by $s(n).$ We have
\begin{align*}
    s(1)=s(2)=0, \quad s(3)=s(4)=1, \quad s(5)=s(6)=3, \quad s(7)=4, \text{ and }  s(8)=3.
\end{align*}

The first result of this paper is a formula for $s(n)$. In order to state it, we set
\begin{align}\label{deflambdatilde}
    \widetilde{\lambda}(n):= \sum_{d|n} \chi_8(d),
\end{align}
where $\chi_8$ is the Dirichlet character modulo $8,$ defined by
\begin{align}\label{defchi8}
    \chi_8(n):= \begin{cases}
        1 &  \text{if } n\equiv 1,3 \pmod8,
        \\ -1 & \text{if } n \equiv 5,7 \pmod8,
        \\ 0 & \text{otherwise}.
    \end{cases}
\end{align}
\begin{theorem}\label{koeffformula}
    For  $n \in \N,$ we have
    \begin{align*}
        s(n)= \frac{S(n)- \widetilde{\lambda}(n)}{2}  - \frac{1}{2} \lambda \! \left(\frac{n}{2}\right)-\sigma\!\left( \frac{n}{4}\right)+4 \sigma \! \left(\frac{n}{8} \right),
    \end{align*}
    where 
    \begin{align*}
        S(n):= \begin{cases}
     %\frac{1}{4} r_4(n)=
      2\sigma(n)-8 \sigma\!\left(\frac{n}{4}\right)  &  \text{if }n\equiv 0 \pmod4,\\
     %\frac{1}{12} r_4(n)=
     \frac{2}{3} \sigma(n)  & \text{if } n\equiv 2 \pmod4,\\
     %\frac{1}{8} r_4(n)=
     \sigma(n)  & \textup{otherwise}.
    \end{cases}
    \end{align*}
\end{theorem}
A direct consequence of this theorem is the following corollary: 
\begin{corollary}\label{sngeq0}
    For  $n \in \N,$ we have
    \begin{align*}
        s(n)  \geq \frac{n}{2}-1.
    \end{align*}
   This implies that $s(n)\geq 0.$  In fact, $s(n)=0$ if and only if $n \in \{1,2\}.$ 
\end{corollary}

Similar to the results presented in Theorem \ref{MercaFactor}, we show that the generating function $K(q)$, also admits a factorisation into an eta quotient namely
\begin{align*}%\label{defG}
    G(q):= \frac{1}{\left(q;q\right)_\infty^2\left(-q^4;q^4\right)_\infty}
\end{align*} and a product of two lacunary $q$-series.
\begin{theorem}\label{Kproduct}
    The function $K(q)$ can be split into two factors
    \begin{align*}
        K(q) = G(q) \sum_{k \in \N_0} \sum_{\substack{m,n \in \N_0\\ \triangle_m+\triangle_n=k}} \zeta(m,n) q^{\triangle_m+\triangle_n},
    \end{align*}
    with $\zeta(m,n) $ as defined in \eqref{defzeta}. 
\end{theorem}
This paper is structured in the following way: In Section \ref{sec:prelims}, we recall some preliminaries on  palindromic polynomials, bounds on divisor sums and combinatorial interpretations of the divisor sums we will deal with in this paper. The proofs of Theorem \ref{koeffformula} and the resulting Corollary \ref{sngeq0} will be presented in Section \ref{sec:FormulaForSmallS}. In the fourth and final section we will establish Theorem \ref{Kproduct}.
\section*{acknowledgements}
The authors thank Kathrin Bringmann for giving insightful feedback on  previous versions of this manuscript.
\section{Preliminaries}\label{sec:prelims}
\subsection{Generating function}
Expanding the quotient in \eqref{genefunc}, we obtain
\begin{align*}
    \frac{q^{n}+q^{3n}}{1+q^{4n}} &= \frac{q^n+q^{3n}-q^{5n}-q^{7n}}{1-q^{8n}}= \left( q^n+q^{3n}-q^{5n}-q^{7n}\right) \sum_{m=0}^\infty  q^{8nm}
    \\&= \sum_{m=0}^\infty \left( q^{(8m+1)n}+q^{(8m+3)n}-q^{(8m+5)n}-q^{(8m+7)n} \right)
    \\&= \sum_{m=0}^\infty \left( q^{(2(4m)+1)n}+q^{(2(4m+1)+1)n}-q^{(2(4m+2)+1)n}-q^{(2(4m+3)+1)n} \right).
\end{align*}
Observing that, for $m \in \mathbb{N}_0,$
\begin{align*}
    (-1)^{ \lfloor \frac{4m}{2} \rfloor}= (-1)^{ \lfloor \frac{4m+1}{2} \rfloor}=1\quad \text{and} \quad (-1)^{ \lfloor \frac{4m+2}{2} \rfloor}=(-1)^{ \lfloor \frac{4m+3}{2} \rfloor}=-1,
\end{align*}
one concludes that $K(q)$ is the generating function of the numbers $s(n). $ 
\subsection{Combinatorics}
In order to derive the formula in Theorem \ref{koeffformula}, we make use of the combinatorial interpretation of $\widetilde{\lambda}.$ 
For $n \geq 1$ Hirschhorn \cite[Theorem 2]{sumsquare} showed that
\begin{align}\label{defr12}
   \widetilde{\lambda}(n)= \frac{1}{2}\# \!\left\{(x,y)\in \mathbb{Z}^2 :x^2+2y^2=n\right\}=:r_{1,2}(n).
\end{align}
Naturally, the definition of $r_{1,2}$ extends to $n=0$ and we have $r_{1,2}(0)=\frac{1}{2}.$ There exists a simple description of the Cauchy convolution of $r_{1,2}$ with itself which we provide in the next lemma.
\begin{lemma}\label{Faltungr12}
    For  $n \in \N$, we have
    \begin{align*}
     \sum_{k=0}^n r_{1,2}(k)r_{1,2}(n-k) =S(n)= \begin{cases}
     %\frac{1}{4} r_4(n)=
      2\sigma(n)-8 \sigma\!\left(\frac{n}{4}\right)  & \text{if } n\equiv 0 \pmod4,\\
     %\frac{1}{12} r_4(n)=
     \frac{2}{3} \sigma(n)  & \text{if } n\equiv 2 \pmod4,\\
     %\frac{1}{8} r_4(n)=
     \sigma(n)  & \textup{otherwise}.
    \end{cases}
    \end{align*}
\end{lemma}
\begin{proof}
Let $n \in \N$ and $k \in \{0,...,n\}.$ We start with the following consideration: 
Given a  solution $(a,c)$ of $a^2+2c^2=k $ and a solution $(b,d)$ of $b^2+2d^2=n-k$ one readily verifies that $(a,b,c,d)$ is a solution to $a^2+b^2+2c^2+2d^2=n.$ With this consideration and (\ref{defr12}), we find that
    \begin{align*}
    \sum_{k=0}^{n} r_{1,2}(k)r_{1,2}(n-k) &= \frac{1}{4} \#\!\left\{(a,b,c,d) \in \mathbb{Z}^4: a^2+b^2+2c^2+2d^2=n\right\}.
\end{align*}
We have 
\begin{align*}2c^2+2d^2= c^2+2cd+d^2+c^2-2cd+d^2=(c+d)^2+(c-d)^2=h^2+f^2,
\end{align*}
if we set $h:=c+d$ and $f:=c-d$. Note that both $h$ and $f$ have the same parity. 

Now let $h$ and $f$ be two integers with the same parity such that $h^2+f^2=n $, then $\frac{h+ f}{2}$ and $\frac{h-f}{2}$ are integers and 
\begin{align*}
   2\!\left(\frac{h+f}{2}\right)^2 +2\!\left( \frac{h-f}{2}\right)^2= \frac{h^2+2hf+f^2+h^2-2hf+f^2}{2}= h^2+f^2=n.
\end{align*} Hence, we obtain
\begin{align*}
    \sum_{k=0}^{n} r_{1,2}(k)r_{1,2}(n-k) =  \frac{1}{4} \# \!\left\{(a,b,h,f)\in \mathbb{Z}^4: a^2+b^2+h^2+f^2=n \text{ and } h\equiv f \pmod2\right\}.
\end{align*}

In order to evaluate the cardinality of this set, we will make use of the fact that the cardinality of the set 
\begin{align*}
    \left\{(a,b,c,d)\in \mathbb{Z}^4: a^2+b^2+c^2+d^2=n\right\}
\end{align*}
is well-known. Jacobi's  four-square theorem (see for example \cite[Theorem 1]{HirschJacobi}) states that 
    \begin{align*}
        r_4(n):=\#\!\left\{(a,b,c,d)\in \mathbb{Z}^4: a^2+b^2+c^2+d^2=n\right\} = 8\!\left( \sigma(n) -4 \sigma \!\left(\frac{n}{4}\right) \right).
    \end{align*}
Next, we study how the additional congruence condition in our set reduces the number of possible solutions.  For this, we distinguish four different cases based on the congruence class of $n$ modulo 4. In each case, we have $h^2+f^2\equiv 0$ or $2 \pmod 4$. 

We start with the case $n \equiv 1 \pmod4:$
\begin{align*}
  a^2+b^2+h^2+f^2 \equiv 1 \pmod4
\end{align*}
admits a solution only if exactly one of $a$ and $b$ is odd and the other three entries are even. So in our case (with the additional congruence condition) we find that there are 
\begin{align*}
    \frac{1}{2} r_4(n)
    %=4 \sum_{4\nmid d |n}d  
    = 4 \!\left( \sigma (n) -4 \sigma \!\left( \frac{n}{4} \right)\right)
\end{align*}
solutions or elements in the set we are considering. 

For $n \equiv 3 \pmod4,$ we obtain
\begin{align*}
      a^2+b^2+h^2+f^2 \equiv 3\pmod4.
 \end{align*}
Any solution of this satisfies that both $h$ and $f$ are odd and exactly one of $a$ or $b$ is even. So also in this case, we are again left with  
\begin{align*}
    \frac{1}{2} r_4(n)=4 \!\left( \sigma (n) -4 \sigma \!\left( \frac{n}{4} \right)\right)
\end{align*}
solutions. 

For even $n,$ we start with the case $n \equiv 0 \pmod4$ 
\begin{align*}
    a^2+b^2+h^2+f^2 \pmod 4.
\end{align*}
For this to hold, either all entries are odd or all are even. In both cases, our additional congruence condition on $h$ and $f$ does not restrict the number of solutions, so in this case we have
\begin{align*}
    r_4(n)= 8 \!\left( \sigma (n) -4 \sigma \!\left( \frac{n}{4} \right)\right)
\end{align*}
many solutions. 

Lastly, we consider the case $n \equiv 2 \pmod4.$
\begin{align*}
    a^2+b^2+h^2+f^2 \equiv 2 \pmod 4.
\end{align*}
This only holds, if exactly two of the four variables are odd and the others are even. So we are  left with
\begin{align*}
 \frac{1}{3}  r_4(n) =\frac{8}{3} \!\left( \sigma (n) -4 \sigma \!\left( \frac{n}{4} \right)\right)
\end{align*}
solutions. Taking the term $\frac{1}{4}$ into account, we obtain the formula claimed in the lemma. 
\end{proof}
\subsection{On divisor sums}
To show the lower bound on the values of $s(n)$ in Corollary \ref{sngeq0}, we compare the values of the divisor sums occurring in the formula stated in Theorem \ref{koeffformula}.
For this we denote the number of divisors of $n \in \N$  by $\sigma_0(n)$, that is 
\begin{align*}
    \sigma_0(n) :=\sum_{d|n} 1 .
\end{align*}
Clearly,
\begin{align*}
    \sigma_0(n) \leq \sigma(n),
\end{align*}
with equality only if $n=1$. For $n>1$ we have the lower bound
\begin{align}\label{sigmageqksigmahalf}
    \sigma(n)= n + \sum_{\substack{d|n\\ d \neq n}} d \geq n + \sum_{\substack{d|n\\ d \neq n}} 1 \geq n + \frac{1}{2} \sigma_0(n).
\end{align}
We also find that
\begin{align}\label{sigmadiff}
    \sigma(n)-\sigma_0(n)= n+ \sum_{\substack{d|n \\ d\neq n} } d  -\sum_{d|n}1\geq n-1 .
\end{align}

Using the bounds $|\chi_8|, |\chi_4|\leq 1$ we get
\begin{align}\label{tildelambdaboundodd}
    \widetilde{\lambda}(n)= \sum_{d|n} \chi_8(d) \leq \sum_{d|n} 1 = \sigma_0(n)  \leq \sigma(n)
    \end{align}
    and 
    \begin{align}\label{lambdaboundodd}
    \lambda(n)= \sum_{d|n} \chi_4(d)  \leq \sum_{d|n} 1= \sigma_0(n)\leq \sigma(n).
\end{align}
As $\chi_8(n)=0$ if $n$ is even, we get for $n=2^\ell k$ with odd $k$ that
\begin{align}\label{tildelambdabound}
   \widetilde{\lambda}(n)= \widetilde{\lambda}\! \left(2^\ell k\right)= \sum_{d|2^\ell k} \chi_8(d) = \sum_{d|k} \chi_8(d) \leq \sum_{d|k} 1 = \sigma_0(k) .
    \end{align} Because $\chi_4(n)=0$ if and only if $n$ is even, the same holds for $\lambda$, so
    \begin{align}\label{lambdabound}
        \lambda(n) \leq \sigma_0(k).
    \end{align}

  Lastly, recall that $\sigma$ is a multiplicative function, 
   that is for $m,n \in \N$ with gcd$(m,n)=1$ we have
    \begin{align*}
        \sigma(m\cdot n)=\sigma(m) \cdot\sigma(n).
    \end{align*}
    So for $n=2^\ell k$ with odd $k$, we have
    \begin{align}\label{sigmamult}
        \sigma \!\left( 2^\ell k \right)= \left(2^{\ell+1}-1\right) \sigma(k).
    \end{align}
\subsection{Palindromic polynomials}
Recall that a \textit{palindromic polynomial} of degree $n \in \mathbb{N}_0$ is a polynomial $p(x)= \sum_{i=0}^n a_i x^i\in \mathbb{C}[x]$ with $a_i = a_{n-i}$ for $i\in \{0,\dots,n\}.$ A well-known fact about palindromic polynomials, which we will use in Section \ref{sec:ProdDecompK}, is that for any given root $\alpha$ of $p$ we have that $\frac{1}{\al}$ is a root of $p$, too (as $a_0=a_n\neq 0,$  $0$ is never a root of a palindromic polynomial). 
\begin{lemma}\label{palindecomp}
Let $g\in \mathbb{C}[x]$ be a palindromic polynomial of degree $2d$ with $d \in \N.$ Then there exists a polynomial $\widehat{g}\in \mathbb{C}[x] $ of degree $d$ such that
\begin{align*}
    g(x)= x^d \widehat{g}\!\left(x+\frac{1}{x}\right).
\end{align*}
\end{lemma}
\begin{proof}
   See \cite{Durand}*{p. 141} for a concise proof.
\end{proof}
Let $P(x)$ be a power series in $x$. As a useful shorthand we write $\left[x^n\right]P$ for the coefficient of the term  $x^n$ in $P.$ For example we have for $m,n \in \N_0$ that 
\begin{align*}
    \left[x^n \right] (1+x)^m= \begin{cases}
        \binom{m}{n} & \text{if } 0\leq n\leq m,
    \\ 0 & \text{otherwise.}
    \end{cases}
\end{align*}
\section{A formula for $s(n)$ and a lower bound }\label{sec:FormulaForSmallS}
\begin{proof}[Proof of Theorem \textup{\ref{koeffformula}}]
    This proof follows the ideas of the proof of Theorem 1.1 of \cite{twoblockpart}. Using  (\ref{deflambdatilde}) and (\ref{defchi8}), we find that
\begin{align*}
    \sum_{n= 1}^\infty  \frac{q^n+q^{3n}}{1+q^{4n}}&= \sum_{n= 1}^\infty\frac{q^n+q^{3n}-q^{5n}-q^{7n}}{1-q^{8n}} 
    \\&= \sum_{n = 1}^\infty  \!\left(q^n+q^{3n}-q^{5n}-q^{7n} \right) \sum_{m=0}^\infty q^{8mn}
    \\ &= \sum_{n = 1}^\infty \sum_{m=0}^\infty \left( q^{(8m+1)n}+q^{(8m+3)n}-q^{(8m+5)n}-q^{(8m+7)n}\right)
    \\ &=\sum_{n= 1}^\infty \!\left(\sum_{m|n} \chi_8(m) \right)q^n= \sum_{n = 1}^\infty \widetilde{\lambda}(n)q^n. 
\end{align*}
With this we can rewrite the generating function $K(q)$ of $s(n)$ as follows:
\begin{align*}
    K(q)=\sum_{n= 1}^\infty s(n)q^n&= \sum_{1 \leq n_1 < n_2} \frac{q^{n_1}+q^{3n_1}}{1+q^{4n_1}}\frac{q^{n_2}+q^{3n_2}}{1+q^{4n_2}}
    \\ &=  \frac{1}{2}\!\left( \sum_{n =1}^\infty \frac{q^n+q^{3n}}{1+q^{4n}}\right)^2 - \frac{1}{2} \sum_{n =1}^\infty \frac{q^{2n}+2q^{4n}+q^{6n}}{\left(1+q^{4n}\right)^2}
  \\&= \frac{1}{2} \!\left(\sum_{n =1}^\infty \widetilde{\lambda}(n)q^n \right)^2 -\frac{1}{2} \sum_{n =1}^\infty\frac{q^{2n}+2q^{4n}+q^{6n}}{\left(1+q^{4n}\right)^2}.
\end{align*}
We will investigate the sum containing $\widetilde{\lambda}$ first:
\begin{align*}
    \frac{1}{2} \!\left(\sum_{n = 1}^\infty \widetilde{\lambda}(n)q^n \right)^2= \frac{1}{2} \sum_{n = 1}^\infty \!\left(\sum_{k=1}^{n-1}  \widetilde{\lambda}(k)\widetilde{\lambda}(n-k) \right)q^n.
\end{align*}
%As we are only interested in the coefficient of $q^n$ we study 
For $n\geq 1,$ we have
\begin{align*}
     \sum_{k=1}^{n-1} \widetilde{\lambda}(k)\widetilde{\lambda}(n-k)&=  \left(\sum_{k=0}^{n} r_{1,2}(k)r_{1,2}(n-k) \right)-2r_{1,2}(n)r_{1,2}(0)
     \\&= \left(\sum_{k=0}^{n} r_{1,2}(k)r_{1,2}(n-k) \right)-r_{1,2}(n)
     = S(n) - \widetilde{\lambda}(n),
\end{align*}
by Lemma \ref{Faltungr12}.
We split the second sum into three parts
\begin{align*}
      \sum_{n = 1}^\infty\frac{q^{2n}+2q^{4n}+q^{6n}}{\left(1+q^{4n}\right)^2} = \sum_{n =1}^\infty \left(\frac{q^{2n}}{\left(1+q^{4n}\right)^2}+ \frac{2q^{4n}}{\left(1+q^{4n}\right)^2}+\frac{q^{6n}}{\left(1+q^{4n}\right)^2}\right)
\end{align*}
and consider these individually. Again, following the author of \cite{twoblockpart}, we get
\begin{align*}
    \sum_{n = 1}^\infty\frac{q^{2n}}{\left(1+q^{4n}\right)^2}=\sum_{m=1}^\infty \frac{1}{2}\! \left(\sum_{d|m} (1+d)\chi_4(d)\right) q^{2m}
\end{align*}
and
\begin{align*}
    \sum_{n = 1}^\infty\frac{2q^{4n}}{\left(1+q^{4n}\right)^2}= \sum_{m=1}^\infty \left(2\sigma(m)-8\sigma \!\left( \frac{m}{2}\right) \right)q^{4m},
\end{align*}
as well as 
\begin{align*}
    \sum_{n = 1}^\infty\frac{q^{6n}}{\left(1+q^{4n}\right)^2}=\sum_{m=1}^\infty \frac{1}{2}\! \left(\sum_{d|m} (1-d)\chi_4(d)\right) q^{2m}.
\end{align*}
Adding these gives
\begin{align*}
     \sum_{n = 1}^\infty\frac{q^{2n}+2q^{4n}+q^{6n}}{\left(1+q^{4n}\right)^2}&= \sum_{n=1}^\infty\left( \left(\sum_{d|\frac{n}{2}} \chi_4(d)\right)+2\sigma\left( \frac{n}{4}\right)-8 \sigma\left(\frac{n}{8} \right) \right)q^n
     \\&= \sum_{n=1}^\infty\left( \lambda \left(\frac{n}{2}\right)+2\sigma\left( \frac{n}{4}\right)-8 \sigma\left(\frac{n}{8} \right) \right)q^n.
\end{align*}
Combining the two results above, and isolating the coefficient of $q^n,$ we obtain 
\begin{align*}
    s(n)= \frac{S(n)-\widetilde{\lambda}(n)}{2} - \frac{\lambda \left(\frac{n}{2} \right)}{2} -\sigma\left(\frac{n}{4} \right) +4\sigma \left( \frac{n}{8} \right),
\end{align*}
the claimed formula. 
\end{proof}
From this formula, we can now derive the result stated in Corollary \ref{sngeq0}:
\begin{proof}[Proof of Corollary \textup{\ref{sngeq0}}]
    For $n \in \{1,2,3,4\}$ simply compare the values of $s(n)$ with the proposed bound.  Next, we distinguish several cases based on the residue classes of $n$ modulo $8$.
    
Let $n=8m=2^{\ell}k$ with odd $k$ and $\ell \geq 3.$
By Theorem \ref{koeffformula} we have 
\begin{align*}
    s(8m)&= \frac{S(8m)-\widetilde{\lambda}(8m)}{2} - \frac{1}{2}
    \lambda(4m) -\sigma(2m) + 4\sigma(m)
    \\&= \sigma(8m)-4 \sigma(2m)-\frac{1}{2} \widetilde{\lambda}(8m) -\frac{1}{2}\lambda(4m)-\sigma(2m) + 4\sigma(m)
    \\ &= \sigma \! \left(2^\ell k\right)-\frac{1}{2} \widetilde{\lambda} \!\left(2^\ell k \right) -\frac{1}{2}\lambda\! \left(2^{\ell-1}k\right)-5\sigma\! \left(2^{\ell-2}k\right) + 4\sigma \!\left(2^{\ell-3}k \right).
\end{align*}
    Using \eqref{tildelambdabound}, \eqref{lambdabound}, and \eqref{sigmamult} we get
\begin{align*}
    s\!\left(2^{\ell} k \right) &= \sigma\! \left(2^\ell k\right)-\frac{1}{2} \widetilde{\lambda}\! \left(2^\ell k \right) -\frac{1}{2}\lambda\! \left(2^{\ell-1}k\right)-5\sigma \!\left(2^{\ell-2}k\right) + 4\sigma\! \left(2^{\ell-3}k \right)
    \\&\geq \left( 2^{\ell+1}-1\right) \sigma(k) -  \sigma_0(k) - 5\! \left( 2^{\ell-1}-1 \right)\sigma(k) + 4\! \left( 2^{\ell-2}-1 \right) \sigma(k)
    \\ &= \left(3\cdot2^{\ell} - 5\cdot 2^{\ell-1} \right) \sigma(k) - \sigma_0(k) \geq  2^{\ell-1}\sigma(k) - \sigma_0(k), 
\end{align*}
as $\ell \geq 3.$ If $k=1$, we are done. Otherwise, we use \eqref{sigmageqksigmahalf} and obtain
\begin{align*}
    s(8m) \geq 2^{\ell-1} \sigma(k) -\sigma_0(k) \geq 2^{\ell-1}k+ 2^{\ell-2} \sigma_0(k)-\sigma_0(k) \geq 2^{\ell-1}k=4m,
\end{align*}
if we recall that $\ell \geq 3.$

Next, let $n=4\cdot k$ with odd $k \geq 3.$ We find, by using \eqref{sigmageqksigmahalf}, \eqref{tildelambdabound}, and \eqref{lambdabound}   that
\begin{align*}
     s(4k)&= \frac{S(4k)- \widetilde{\lambda}(4k)}{2} - \frac{1}{2}
    \lambda(2k) -\sigma(k) 
    = \sigma(4k) - 4\sigma(k) - \frac{1}{2} \tilde{\lambda}(4k) -\frac{1}{2} \lambda(2k) - \sigma(k)
    \\&\geq 2 \sigma(k) - \sigma_0(k) \geq 2 k.
\end{align*}

For $n=4k+2$ with positive integer $k,$  we get
\begin{align*}
     s(4k+2)&= \frac{S(4k+2)-\widetilde{\lambda}(4k+2)}{2} - \frac{1}{2} \lambda(2k+1) 
     = \frac{\sigma(4k+2)}{3}- \frac{1}{2} \tilde{\lambda}(4k+2) - \frac{1}{2} \lambda(2k+1)
     \\ &\geq \sigma(2k+1)  - \sigma_0(2k+1) \geq 2k ,
\end{align*}
by using \eqref{sigmadiff},  \eqref{lambdaboundodd}, \eqref{tildelambdabound}, and \eqref{sigmamult}.

Lastly, if $n$  is odd, that is $n=4k+1$ or $n=4k+3$ with  $k\geq 1.$ In this case, applying \eqref{sigmadiff} and \eqref{tildelambdaboundodd} gives
\begin{align*}
    s(4k+1)&= \frac{S(4k+1)-\widetilde{\lambda}(4k+1)}{2} 
\geq \frac{\sigma(4k+1)- \sigma_0(4k+1)}{2} \geq \frac{4k+1-1}{2} = 2k.
\end{align*}
The case $n=4k+3$ is treated analogously.
\end{proof}
Using the same techniques, we can improve the lower bound on $a(n)$ for $n \geq 3$ stated by Merca in \cite[Corollary 1.2]{twoblockpart}:
\begin{lemma}
    For $n\in \N$, we have
    \begin{align*}
        a(n) \geq \frac{n-2}{8}.
    \end{align*}
\end{lemma}
\begin{proof}
%For $n \in \{1,2,3,4,5\}$ compare the values of $a(n)$ with the proposed bound. 
We use the formula for $a(n)$ from Theorem \ref{MercaFormula} and distinguish bases on the residue classes of $n$ modulo $4$.

     If $n$ is odd, combining \eqref{sigmadiff}  and \eqref{lambdaboundodd} gives 
    \begin{align*}
        a(n)= \frac{\sigma(n)-\lambda(n)}{4} \geq  \frac{\sigma(n)-\sigma_0(n)}{4}\geq \frac{n-1}{4}.
    \end{align*}

    Next, if $n=2k$ with odd $k$, we find by using  \eqref{sigmadiff}, \eqref{lambdabound}, and \eqref{sigmamult}, that
    \begin{align*}
        a(n)= \frac{\sigma(2k)-\lambda(2k)}{4} - \frac{\sigma(k)}{2}\geq \frac{\sigma(k)-\sigma_0(k)}{4} \geq \frac{k-1}{4}= \frac{n-2}{8}.
    \end{align*}

    Lastly, if $n=2^\ell k$ with odd $k$ and $\ell \geq 2$ we obtain
    \begin{align*}
        a(n)&= \frac{\sigma \!\left(2^\ell k \right)-\lambda \!\left(2^\ell k \right)}{4} - \frac{\sigma\!\left(2^{\ell-1}k\right)}{2}+ \sigma\!\left(2^{\ell-2}k\right) = \frac{\left(2^{\ell+1}-3\right)\sigma(k)-\lambda\!\left(2^{\ell}k\right)}{4} \\&\geq \frac{\left(2^{\ell+1}-3\right)\sigma(k)-\sigma_0(k)}{4},
    \end{align*}
    using  \eqref{lambdabound} and \eqref{sigmamult}. If $k=1,$ we have 
    \begin{align*}
        a(n) \geq \frac{2^{\ell+1}-3-1}{4}= \frac{2^{\ell+2}-8}{8}=  \frac{2^\ell +3\cdot 2^\ell-8}{8}\geq \frac{2^{\ell}}{8}= \frac{n}{8},
    \end{align*}
    since $\ell \geq 2.$
    If $k> 1,$ we find, 
    \begin{align*}
        a(n) &\geq \frac{\left(2^{\ell+1}-3\right)\sigma(k)-\sigma_0(k)}{4}= \frac{\left(2^\ell+\left(2^\ell-3 \right) \right)\sigma(k)-\sigma_0(k)}{4} \geq\frac{2^\ell\sigma(k)-\sigma_0(k)}{4}
        \\&\geq \frac{2^\ell k+2^{\ell-1}\sigma_0(k)-\sigma_0(k)}{4} \geq \frac{2^\ell k}{4}= \frac{n}{4},
    \end{align*}
    by employing \eqref{sigmageqksigmahalf} and the fact that $\ell \geq 2$.
\end{proof}
\section{The product decomposition of $K$}\label{sec:ProdDecompK}
Firstly, we will  provide some auxiliary results and combine them at the end of this section to prove Theorem \ref{Kproduct}. 
To begin, we follow the arguments of Merca \cite{twoblockpart} and define the function
\begin{align*}%\label{prod}
    K(q,z):= \prod_{n =1}^\infty \left(1+z \frac{q^n+q^{3n}}{1+q^{4n}}\right).
\end{align*}
By (\ref{genefunc}) the generating function of $s(n)$ is exactly
the coefficient of $z^2$ of $K(q,z)$, i.e.,
\begin{align*}
    \left[z^2 \right]K(q,z)=K(q).
\end{align*}
\begin{lemma}\label{Kqfactor}
    The function $K(q,z)$ admits a factorisation 
    \begin{align*}
    K(q,z)&=G(q)  \sum_{m = 0}^\infty  \frac{\al ^{m+1}+\al^{-m}}{1+\al}q^{\triangle_m}\sum_{n = 0}^\infty  \frac{\ga^{n+1}+\gamma^{-n}}{1+\gamma}q^{\triangle_n},
\end{align*}
where $\al $ and $\ga$ are two distinct roots of the polynomial $x^4-zx^3-zx+1$, such that $\alpha + \frac{1}{\alpha}= \frac{z+ \sqrt{z^2+8}}{2}$ and  $\ga + \frac{1}{\ga} = \frac{z- \sqrt{z^2+8}}{2}.$
\end{lemma}
\begin{proof}
   We have
\begin{align*}
    1+z \frac{q^n+q^{3n}}{1+q^{4n}}= \frac{1+zq^n+zq^{3n}+q^{4n}}{1+q^{4n}}.
\end{align*}
We now consider the palindromic polynomial $g(x):=x^4-zx^3-zx+1$ with (complex) roots $\al , \be , \ga , \de$. Factoring into linear terms, we get
\begin{align*}
    g(x)=x^4-zx^3-zx+1=(x-\al)(x-\be)(x-\ga)(x-\de).
\end{align*} 
Expanding this and comparing the coefficients, we deduce
\begin{align*}%\label{koeffgleichungen}
 \al\be\ga+\al\be\de+\al\ga\de+\be\ga\de= z,\\
 \al\be+  \al\ga+ \al\de+ \be\ga+ \be\de+ \ga\de=0,\\
    \al+\be+\ga+\de=z .    
\end{align*} 
With this, we have
\begin{align*}
    (1+\al q^n)(1+\be q^n)(1+\ga q^n)(1+\de q^n)= q^{4n}+zq^{3n}+zq^n+1.
\end{align*}

As $g$ is palindromic, we recall that for each root $\al$ of $g$ we have that $\frac{1}{\al} $ is also a root, so without loss of generality,  we assume
\begin{equation*}\label{rezi}
   \beta = \al^{-1}\quad\text{and} \quad\de=\ga^{-1}.
\end{equation*}
Employing this, we rewrite
\begin{align*}
    K(q,z) &= \prod_{n =1}^\infty \left(1+z \frac{q^n+q^{3n}}{1+q^{4n}}\right)
    = \prod_{n = 1}^\infty \frac{1+zq^n+zq^{3n}+q^{4n}}{1+q^{4n}}
    \\&= \prod_{n = 1}^\infty  \frac{ (1+\al q^n)(1+\be q^n)(1+\ga q^n)(1+\de q^n)}{1+q^{4n}}
    \\&= \frac{\left( -\al q;q\right)_\infty\!\left(-\frac{q}{\al};q  \right)_\infty\!\left(-\ga q;q \right)_\infty\!\left(-\frac{q}{\ga};q \right)_\infty}{\left(-q^4;q^4\right)_\infty}.
\end{align*}
Now applying the Jacobi triple product identity yields
\begin{align*}
    K(q,z) &= G(q) \sum_{m \in \mathbb{Z}}  \frac{\al^m }{1+\al}q^{\frac{m(m-1)}{2}}
    \sum_{n\in \mathbb{Z}} \frac{\ga^n}{1+\ga} q^{\frac{n(n-1)}{2}}.
\end{align*}
Grouping together the terms corresponding to $m$ and $1-m$, we get the desired identity, after shifting the index by $1$. 
Note that in the entire proof and in the resulting product representation the roles of $\al$ and $\ga$ are interchangeable. We will now determine their choices with the following consideration: 

Firstly, $g$  has at least two distinct roots, as assuming that it only has one root $a\in \C$ leads to
\begin{align*}
   g(x)&= (x-a)^4 = x^4 - 4ax^3+ 6a^2x^2- 4a^3x+a^4= x^4-zx^3+0x^2-zx+1,
\end{align*}
 a contradiction. This establishes the inequality of $\al $ and $\ga$. Due to Lemma \ref{palindecomp} there exists a polynomial $\widehat{g}$ such that  $g$ factors into
\begin{align}\label{gdecomp}
    g(x)= x^2\widehat{g}\!\left(x+\frac{1}{x}\right).
\end{align}
In this case we find $\widehat{g}(x)= x^2-zx-2$. The roots $x_1, x_2$ of $\widehat{g}$ are given by
\begin{align*}
    x_{1/2}= \frac{z \pm \sqrt{z^2+8}}{2}.
\end{align*}
As $\al, \be, \ga$, and $\de$ are all the roots of $g$, (\ref{gdecomp}) gives that $\al + \frac{1}{\al}, \be+\frac{1}{\be}, \ga+ \frac{1}{\ga}$, and $\de+\frac{1}{\de}$ are all the roots of $\widehat{g}.$ As
\begin{align*}
    \al+\frac{1}{\al}%= \be^{-1}+ \frac{1}{\frac{1}{\be}}
    = \be+\frac{1}{\be} \quad \text{and} \quad \ga+\frac{1}{\ga}= \de+\frac{1}{\de},
\end{align*}
we can choose $\al$ and $\ga$ to be distinct, such that
\begin{align*}
    \al +\frac{1}{\al}=\frac{z + \sqrt{z^2+8}}{2} \quad \text{and}\quad \ga+ \frac{1}{\ga}= \frac{z - \sqrt{z^2+8}}{2}. 
\end{align*}
This completes the proof. 
\end{proof}
\begin{rem}
    Since the gap between two consecutive triangular numbers grows, we find that the two $q$-series
\begin{align*}
    \sum_{m = 0}^\infty  \frac{\al ^{m+1}+\al^{-m}}{1+\al}q^{\triangle_m} \quad \text{and} \quad \sum_{n = 0}^\infty\frac{\ga^{n+1}+\gamma^{-n}}{1+\gamma}q^{\triangle_n}
\end{align*} are indeed lacunary. 
\end{rem}
Since we are interested in the coefficient of the $z^2$ term in $K(q,z)$, we consider the quotients 
\begin{align*}
   F_m(z):= \frac{\al^{m+1}+\al^{-m}}{1+\alpha} \quad \text{and} \quad H_n(z):=\frac{\ga^{n+1}+\ga^{-n}}{1+\ga},
\end{align*}
as
\begin{align}
    K(q)&=\left[ z^2\right]K(q,z)= \left[ z^2\right]G(q)  \sum_{m = 0}^\infty F_m(z) q^{\triangle_m}\sum_{n =0}^\infty  H_n(z)q^{\triangle_n}\notag
    \\&= G(q)   \sum_{k=0}^\infty \sum_{\substack{m,n \in \N_0\\ \triangle_m+\triangle_n=k}} \left[z^2\right] \left(F_m(z)H_n(z)\right) q^{k}, \label{eq:KisGSumFH}
\end{align}
by Lemma \ref{Kqfactor}. In order to determine the coefficient of $z^2$ of $F_m(z)H_n(z)$, we now examine $F_m(z)$ and $H_n(z)$ and determine their constant terms, as well as their coefficients of $z$ and $z^2$.

For this, we rewrite
\begin{align*}
    \frac{\al^{m+1}+\al^{-m}}{1+\al}= \al^{-m} \frac{1+\alpha^{2m+1}}{1+\al} = \al^{-m}
    \frac{1- (-\al)^{2m+1}}{1-(-\al)}=  \sum_{n=0}^{2m} (-\al)^{n-m}.
\end{align*}

This gives
\begin{align*}
  F_m(z) &= \sum_{n=0}^{2m}(-1)^n \al^{n-m} = (-1)^m\sum_{n=-m}^m (-1)^n \al^n 
  =(-1)^m+  (-1)^m \sum_{n=1}^m (-1)^n \left( \al^n+\al^{-n}\right)
  \\&= (-1)^m + (-1)^m \sum_{n=1}^m (-1)^n B_n,
\end{align*}
with $B_n:= \al^n+\al^{-n}.$ We set $u:= \al+ \al^{-1}.$ The first values are given by $B_0=2, B_1= \al+\frac{1}{\al}=u= \frac{z+ \sqrt{z^2+8}}{2},$ by  Lemma \ref{Kqfactor} and $B_2= \al^2+\al^{-2}= \left(\al +\al^{-1}\right)^2-2=u^2-2$. A quick calculation reveals
\begin{align*}
    uB_n  = u\!\left(\al^n+\al^{-n} \right) = B_{n+1}+B_{n-1}.
\end{align*}
This can be rearranged in order to obtain the recursion formula
\begin{align}\label{Bnrecursion}
    B_{n+1}= u B_n -B_{n-1}.
\end{align}
With this, we can derive an explicit representation of $B_n$ in terms of powers of $u$: 
\begin{lemma}\label{BpowerU}
For $n \in \mathbb{N},$ we have that 
\begin{align*}
B_n= 
    \sum_{k=0}^{\lfloor\frac{n}{2}\rfloor} (-1)^k \frac{n}{n-k} \binom{n-k}{k} u^{n-2k}.
\end{align*}
\end{lemma}
\begin{proof}
    We prove this by induction on $n$ for $n \in \mathbb{N}.$ For the base case, we have
    \begin{align*}
        B_1=u = \sum_{k=0}^0 (-1)^k \frac{1}{1-k} \binom{1-k}{k} u^{1-2k}
    \end{align*}
    and
    \begin{align*}
        B_2= u^2-2= \sum_{k=0}^1 (-1)^k \frac{2}{2-k} \binom{2-k}{k} u^{2-2k}.
    \end{align*}
       For the induction step, we have to show that
    \begin{align*}
        B_{n+1}= \sum_{k=0} ^{\lfloor \frac{n+1}{2} \rfloor} (-1)^k \frac{n+1}{n+1-k} \binom{n+1-k}{k} u^{n+1-2k}.
    \end{align*}
   Using the recursion formula \eqref{Bnrecursion}, we get 
    \begin{align}
       B_{n+1} &=u B_{n}-B_{n-1}\notag
        \\ &\hspace{-0.4cm}= u \sum_{k=0}^{\lfloor\frac{n}{2}\rfloor} (-1)^k\frac{n}{n-k} \binom{n-k}{k} u^{n-2k} - \sum_{k=0}^{\lfloor\frac{n-1}{2}\rfloor} (-1)^k \frac{n-1}{n-1-k} \binom{n-1-k}{k} u^{n-1-2k}\notag
        \\&\hspace{-0.4cm}=  \sum_{k=0}^{\lfloor\frac{n}{2}\rfloor} (-1)^k \frac{n}{n-k} \binom{n-k}{k} u^{n-(2k-1)}  + \sum_{k=0}^{\lfloor\frac{n-1}{2}\rfloor} (-1)^{k+1}\frac{n-1}{n-1-k} \binom{n-1-k}{k} u^{n-1-2k}.\label{eq:BRecursionInPowersOfu}
    \end{align}
    Adding the coefficients of $(-1)^k u^{n+1-2k}$ of both sums, gives
    \begin{align*}
        &\frac{n}{n-k} \binom{n-k}{k} + \frac{n-1}{n-1-(k-1)} \binom{n-1-(k-1)}{k-1} \\
        &= \frac{1}{n-k}  \left( n\binom{n-k}{k} +(n-1) \binom{n-k}{k-1}  \right)
        \\&= \frac{(n-k-1)!}{k!} \left( \frac{n}{(n-2k)!} + \frac{(n-1)k}{(n-2k+1)!}\right)
        \\&= \frac{(n-k-1)!}{k!(n+1-2k)!} \left( n^2+n-kn-k\right) 
        \\&= \frac{(n-k-1)!(n+1)(n-k)}{k!(n+1-2k)!} 
        = \frac{n+1}{n+1-k} \binom{n+1-k}{k}.
    \end{align*}
    
    For $k=0$ in the left sum of \eqref{eq:BRecursionInPowersOfu}, we get the term $u^{n+1}$, which is exactly the leading term of $B_{n+1}.$ 
    
    Lastly, if $n$ is odd,  the term for $k=\frac{n-1}{2}$ in the right sum of \eqref{eq:BRecursionInPowersOfu} is left over. It evaluates to
    \begin{align*}
        (-1)^{ \frac{n-1}{2}+1} \frac{n-1}{n-1- \frac{n-1}{2}} \binom{n-1-\frac{n-1}{2}}{\frac{n-1}{2}}u^{n-1-2\frac{n-1}{2}}
        =(-1)^{\frac{n+1}{2}} 2\binom{\frac{n-1}{2}}{\frac{n-1}{2}} = (-1)^{\frac{n+1}{2}} 2,
    \end{align*}
    which is exactly the term for $k=\frac{n+1}{2}$ in $B_{n+1}$. 
\end{proof}
For the sake of brevity set $w:=\ga + \ga^{-1}= \frac{z-\sqrt{z^2+8}}{2}$. Arguing as we did above, we get that
\begin{align*}
    H_m(z)= (-1)^m + (-1)^m \sum_{n=1}^m (-1)^n C_n,
\end{align*}
with $C_n:= \ga^n+\ga^{-n}$ and $C_{n+1}=wC_n-C_{n-1}.$ Analogously to the way we expressed $B_n$ in terms of powers of $u$, we can express the $C_n$ as powers of $w$:
\begin{lemma}\label{CpowerU}
For $n \in \mathbb{N}$, we have that 
\begin{align*}
C_n= 
    \sum_{k=0}^{\lfloor\frac{n}{2}\rfloor} (-1)^k \frac{n}{n-k} \binom{n-k}{k} w^{n-2k}.
\end{align*}
\end{lemma}
\begin{proof}
    The proof of this lemma is analogous to the one of the previous lemma.
\end{proof}
With these auxiliary results, we can now provide a proof for Theorem \ref{Kproduct}:
\begin{proof}[Proof of Theorem \textup{\ref{Kproduct}}]
We start by expanding both $u$ and $w$ as power series in $z$. For $z $ close to $0$, we have
\begin{align*}
    u=\frac{z+\sqrt{z^2+8}}{2}= \frac{z+2\sqrt{2} \sqrt{1+\frac{z^2}{8}}}{2}= \sqrt{2}+ \frac{z}{2}+ \frac{z^2}{8\sqrt{2}} + O\!\left(z^3\right).
\end{align*}
This gives 
\begin{align}\label{uhochn}
    u^n = \sqrt{2}^n + \sqrt{2}^{n-3}n z +\sqrt{2}^{n-8} n^2 z^2+ O\!\left(z^3\right). 
\end{align}
Similarly, for $w$ we obtain
\begin{align*}
    w=\frac{z-\sqrt{z^2+8}}{2}= -\sqrt{2}+ \frac{z}{2}-\frac{z^2}{8\sqrt{2}} + O\!\left(z^4\right)
\end{align*} and hance
\begin{align}\label{whochn}
    w^n= \left(-\sqrt{2} \right)^n +  \left(-\sqrt{2}\right)^{n-3} nz +\left(-\sqrt{2}\right)^{n-8} n^2 z^2+ O\!\left(z^3\right).
\end{align}
From \eqref{uhochn}, \eqref{whochn}, and Lemma \ref{BpowerU} as well as Lemma \ref{CpowerU}, we conclude
\begin{align*}
    F_m(z)= (-1)^m &+ (-1)^m\sum_{n=1}^m (-1)^n \sum_{k=0}^{\lfloor\frac{n}{2} \rfloor} (-1)^k \frac{n}{n-k}  \binom{n-k}{k} \\
    &\times \left( 2^{\frac{n-2k}{2}} + 2^{\frac{n-2k-3}{2}}(n-2k) z +2^\frac{n-2k-8}{2} (n-2k)^2 z^2 + O\!\left(z^3\right) \right)
\end{align*}
and  
\begin{align*}
       H_m(z)= (-1)^m &+ (-1)^m\sum_{n=1}^m (-1)^n \sum_{k=0}^{\lfloor\frac{n}{2} \rfloor} (-1)^k \frac{n}{n-k}  \binom{n-k}{k} \\
    &\times \bigg( (-1)^{n-2k} 2^{\frac{n-2k}{2}} +(-1)^{n-2k-3} 2^{\frac{n-2k-3}{2}}(n-2k) z 
    \\&\hspace{0.7cm}+ (-1)^{n-2k-8}2^\frac{n-2k-8}{2} (n-2k)^2 z^2 + O\!\left(z^3\right) \bigg) .
\end{align*}
Combining, we obtain
\begin{align}\label{defzeta}
    \left[ z^2 \right] \!\left(F_m(z)H_n(z)\right)&= \left((-1)^m + \sum_{\ell=1}^m\sum_{k=0}^{ \lfloor \frac{\ell}{2} \rfloor} (-1)^{m+\ell+k} \frac{\ell}{\ell-k} \binom{\ell-k}{k} 2^{\frac{\ell-2k}{2}} \right)\notag\\ &\times \left( \sum_{j=1}^n\sum_{t=0}^{ \lfloor \frac{j}{2} \rfloor} (-1)^{n+t} \frac{j(j-2t)^2}{j-t} \binom{j-t}{t} 2^{\frac{j-2t-8}{2}}\right)  \notag
    \\ &+ \left(\sum_{\ell=1}^m\sum_{k=0}^{ \lfloor \frac{\ell}{2} \rfloor} (-1)^{m+\ell+k} \frac{\ell(\ell-2k)}{\ell-k} \binom{\ell-k}{k} 2^{\frac{\ell-2k-3}{2}} \right) \notag\\ &\times \left(-\sum_{j=1}^n\sum_{t=0}^{ \lfloor \frac{j}{2} \rfloor} (-1)^{n+t}\frac{j(j-2t)}{j-t} \binom{j-t}{t} 2^{\frac{j-2t-3}{2}} \right) \notag
    \\ &+ \left( \sum_{\ell=1}^m\sum_{k=0}^{ \lfloor \frac{\ell}{2} \rfloor} (-1)^{m+\ell+k} \frac{\ell(\ell-2k)^2}{\ell-k} \binom{\ell-k}{k} 2^{\frac{\ell-2k-8}{2}}\right) \notag\\ &\times \left( (-1)^n+ \sum_{j=1}^n\sum_{t=0}^{ \lfloor \frac{j}{2} \rfloor} (-1)^{n+t} \frac{j}{j-t} \binom{j-t}{t} 2^{\frac{j-2t}{2}}\right)=: \zeta(m,n).
\end{align}
Plugging this into \eqref{eq:KisGSumFH} yields
\begin{align*}
    K(q)= G(q) \sum_{k \in \N_0} \sum_{\substack{m,n \in \N_0\\ \triangle_m+\triangle_n=k}} \zeta(m,n) q^{\triangle_m+\triangle_n},
\end{align*}
the desired result. 
\end{proof}
\begin{rem}
    A short computation shows that
    \begin{align*}
        \frac{K(q)}{G(q)}= q^3-q^4 -2q^6-q^7 + O\!\left(q^9\right).
    \end{align*}
    Thus $\zeta(0,0)=\zeta(1,1)=0$ and $\zeta(1,0)+\zeta(0,1)=0.$
\end{rem}

%\begin{rem}
%In the sum above, we only consider $k \in \mathbb{N}$ such that 
%$k= \triangle_n+\triangle_m$ for $n,m \in \mathbb{N}.$ A %characterization of these $k$ is given by Bhattacharya in \cite[Theorem 1]{Bhattacharya2024Sum}:
%$k=\triangle_n+\triangle_m$ if and only if $4k+1$ is the sum of two squares. 
%\end{rem}


\begin{bibsection}
\begin{biblist}

\bib{AndToP}{book}{
  author    = {George E. Andrews},
  title     = {The Theory of Partitions},
  publisher = {Addison-Wesley},
  address   = {Reading, Mass. : London},
  year      = {1976},
  pages     = {xiv, 255},
  series    = {Encyclopedia of Mathematics and Its Applications},
}

\bib{AndDast}{article}{
    author = {George E. Andrews},
    author = {Manosij G. Dastidar},
    title = {$p(5n + 4)$ again},
    journal = {The Ramanujan Journal},
    number = {69},
    year = {2025}
    pages   = {Article 26}
}

\bib{Durand}{book}{
    author = {Durand, Émile},
    title = {Tome I: Équations du type $F(x) = 0$},
    series = {Solutions numériques des équations algébriques},
    note = {(French)},
    year = {1960/61},
    publisher = {Masson et Cie},
    place = {Paris}
}
\bib{hardy2008introduction}{book}{
  author    = {Godfrey H. Hardy},
  author    ={Edward M. Wright},
  title     = {An Introduction to the Theory of Numbers},
  edition   = {6},
  publisher = {Oxford University Press},
  year      = {2008},
  address   = {Oxford; New York}
}


\bib{HirschJacobi}{article}{
    author= {Michael D. Hirschhorn}, 
    title={A Simple Proof of Jacobi's Four-Square Theorem},
    year={1987},
    journal={Proceedings of the American Mathematical Society},
    volume={101}
    pages={436–438} 
}


\bib{sumsquare}{article}{
author= {Michael D. Hirschhorn},
title={The number of representations of a number
by various forms},
year={2005},
journal={Discrete Mathematics}
page={205-211}
}




\bib{twoblockpart}{webpage}{
  author    = {Mircea Merca},
  title     = {The two-block odd partition function},
  year      = {2026},
url={https://arxiv.org/abs/2609.33770}
}



%\bib{Bhattacharya2024Sum}{article}{
%  author    = {Soumya Bhattacharya},
%  title     = {Sum of Two Triangular Numbers},
%  journal   = {Resonance: Journal of Science Education},
%  volume    = {29},
%  number    = {6},
%  pages     = {857--861},
%  year      = {2024},
%  doi       = {10.1007/s12045-024-0857-z},
%  url       = {https://link.springer.com/article/10.1007/s12045-024-0857-z}
%}
\end{biblist}
\end{bibsection}
\end{document}